\documentclass[12pt]{article}

\usepackage{amsmath, amssymb}
\usepackage{setspace}

\usepackage{amsthm}

\usepackage[margin=1in]{geometry}
\usepackage{tikz}
\usepackage{graphicx}

\usetikzlibrary{shadows}

\newtheorem{theorem}{Theorem}[section]
\newtheorem{corollary}[theorem]{Corollary}
\newtheorem{lemma}[theorem]{Lemma}
\newtheorem{proposition}[theorem]{Proposition}

\theoremstyle{definition}
\newtheorem{definition}[theorem]{Definition}
\newtheorem{construction}[theorem]{Construction}

\begin{document}

\begin{center}
{\Large \textbf{Real-Rootedness via Pendant Extensions and Clique Graphs}\par}

\vspace{1.25em}

{\large Lale Baylar \par}

\vspace{0.5em}

Department of Mathematics, Harvard University\\
1 Oxford Street, Cambridge, MA 02138\\
\texttt{lalebaylar@college.harvard.edu}
\end{center}

\vspace{0.5em}

\begin{abstract}
The independent set sequences of graphs have been widely studied, but only recently have analogous questions been considered for strong independent set sequences of hypergraphs. We develop two tools for proving and preserving real-rootedness of strong independence polynomials. The first is a pendant-edge transform for uniform pendant hyperedge attachments; it preserves real-rootedness when one or two pendant hyperedges are attached at each vertex, and this range is sharp. The second uses clique graphs and a theorem of Chudnovsky and Seymour on real-rootedness of independence polynomials of claw-free graphs to prove that any finite hypergraph in which every vertex lies in at most two hyperedges has a real-rooted strong independence polynomial. For linear hypertrees, this degree condition exactly characterizes when the clique graph is claw-free. We apply these methods to pendant extensions of linear hyperpaths and to selective pendant attachments related to partial hypercombs.
\end{abstract}

\vspace{0.5em} 

\section{Introduction}\label{sec:introduction}

We study independent set sequences in graphs and strong independent set sequences in hypergraphs, with particular attention to linear hypertrees. Throughout this paper, all graphs and hypergraphs are finite, simple, and undirected. In particular, graphs have no loops and every edge has multiplicity $1$; similarly, hypergraphs have no repeated hyperedges, and unless otherwise stated, every hyperedge has size at least $2$. A \textit{graph} is a pair $G=(V,E)$, where $V$ is a vertex set and $E$ is a set of two-element edges. A \textit{hypergraph} is a pair $H=(V,E)$, where $V$ is a vertex set and $E$ is a set of hyperedges, each of which is a subset of $V$.

This paper is motivated by work on independence polynomials and independent set sequences. Given a graph $G$, let $i_k(G)$ denote the number of independent sets of $G$ of size $k$. The \textit{independence polynomial} of $G$ is
\[
    I(G;x)=\sum_{k\geq 0} i_k(G)x^k.
\]
A central question is when the resulting coefficient sequence is unimodal or log-concave, or when the independence polynomial itself is real-rooted. Alavi, Malde, Schwenk, and Erd\H{o}s \cite{alavi1987} showed that independence sequences of general graphs are highly unconstrained. In contrast, trees and related graph families have motivated sharper questions and results. For example, Galvin and Hilyard \cite{galvinhilyard2018} studied independence sequences for several families of trees, Wang and Zhu \cite{wangzhu2011} proved unimodality results for certain tree families, and more recent work has shown that trees do not always have log-concave independence sequences \cite{kadrawilevit2025,galvin2025}.

In the hypergraph setting, there are different notions of independence, and we focus on strong independence: a set of vertices is \textit{strongly independent} if it contains at most one vertex from each hyperedge. This is the notion used by Galvin and Sharpe \cite{galvinsharpe2026} in their work on independent set sequences of linear hypertrees. They prove strong positive results for several important families: linear hyperpaths have real-rooted strong independence polynomials, linear hyperstars have log-concave strong independent set sequences, and uniform linear hypercombs satisfy an almost-unimodality result.

Motivated by Galvin and Sharpe \cite{galvinsharpe2026}, a natural next direction is to understand partial hypercombs, which interpolate between linear hyperpaths and full hypercombs by attaching additional hyperedges, or ``teeth,'' at selected spine vertices. The methods developed in this paper give two approaches to this direction.

The first main result of this paper is a pendant-edge transform formula for strong independence polynomials. In the graph setting, related transformations of independence polynomials have been studied for rooted products and graph coronas \cite{rosenfeld2010,levitmandrescu2016}. The pendant construction considered here is closely related to these rooted graph operations: after replacing each hyperedge by a clique on the same vertex set, each pendant hyperedge becomes a rooted clique attached at its original vertex. The contribution here is to formulate the corresponding transform directly for strong independence polynomials of hypergraphs and to use it together with hypergraph structure. If $H$ has $n$ vertices and $H^{[a,b]}$ is obtained by attaching $b$ pendant hyperedges at every vertex, each with $a$ newly added auxiliary vertices, then
\[
I_s(H^{[a,b]};x)=(1+ax)^{bn}
I_s\left(H;\frac{x}{(1+ax)^b}\right).
\]
As a consequence, if $I_s(H;x)$ is real-rooted, then $I_s(H^{[a,1]};x)$ and $I_s(H^{[a,2]};x)$ are real-rooted. We also show that this range is sharp: for $b\geq 3$, the transform does not preserve real-rootedness in any positive-degree real-rooted case.

The second method uses clique graphs. Strong independent sets of a hypergraph $H$ are exactly ordinary independent sets of the clique graph $K(H)$, so $I_s(H;x)=I(K(H);x)$ (see Section~\ref{sec:clique-graphs} for the relevant definitions and formal statements). Using the Chudnovsky-Seymour theorem on real-rootedness of independence polynomials of claw-free graphs \cite[1.1]{chudnovskyseymour2007}, we derive a general degree-two criterion: if every vertex of a finite hypergraph lies in at most two hyperedges, then its strong independence polynomial is real-rooted. The more structural statement is the converse for linear hypertrees: in that setting, the degree-two condition is exactly equivalent to the clique graph being claw-free.

The two methods are complementary. The pendant-edge transform can preserve real-rootedness even when the resulting clique graph contains claws. In particular, it gives real-rooted pendant extensions of degree-at-most-two linear hypertrees whose clique graphs may contain induced claws. On the other hand, the clique-graph criterion applies naturally to selective, nonuniform pendant attachments as long as no vertex ends up lying in more than two hyperedges. Together, these results provide a foundation for studying more irregular families such as partial hypercombs. They connect Galvin-Sharpe's linear hypertree questions with graph-theoretic real-rootedness results such as the Chudnovsky-Seymour theorem, while also identifying where these tools stop.

These methods do not resolve the full partial hypercomb problem. The remaining difficulty is that arbitrary partial hypercombs may combine nonuniform attachment patterns with vertices lying in three hyperedges. The first falls outside the uniform pendant-edge transform, and the second creates induced claws in the clique graph, preventing a direct application of the claw-free criterion. Thus partial hypercombs remain a natural open problem arising from Galvin and Sharpe's work, while the results here identify several real-rooted families nearby.

The paper is organized as follows. In Section~\ref{sec:preliminaries}, we introduce the necessary hypergraph definitions and strong independence polynomials. In Section~\ref{sec:pendant-transform-section}, we prove the pendant-edge transform formula, the real-rootedness preservation theorem for $b=1,2$, and the sharpness result for $b\geq 3$. In Section~\ref{sec:linear-hyperpaths}, we apply the transform to linear hyperpaths using the real-rootedness theorem of Galvin and Sharpe \cite{galvinsharpe2026}. In Section~\ref{sec:clique-graphs}, we introduce clique graphs, derive the general degree-two real-rootedness criterion, and prove the claw-free characterization for linear hypertrees. In Section~\ref{sec:combining}, we combine the two methods to obtain real-rootedness results for uniform and selective pendant attachments. Finally, in Section~\ref{sec:further-questions}, we discuss questions motivated by partial hypercombs.

\section{Hypergraph Preliminaries and Strong Independence Polynomials}\label{sec:preliminaries}

We now introduce the hypergraph terminology used throughout the paper.
\\ \\
Recall that a \textit{hypergraph} $H$ consists of a vertex set $V(H)$ and a set of hyperedges $E(H)$, where each hyperedge is a subset of $V(H)$.

A hypergraph $H$ is called a \textit{hypertree} if there exists an ordinary tree $T$ with vertex set $V(H)$ such that every hyperedge $e\in E(H)$ induces a connected subtree of $T$. In other words, for each hyperedge $e$, the subgraph of $T$ induced by the vertices of $e$ is connected.

There is also an equivalent characterization of hypertrees using the Helly property and the line graph. A hypergraph $H$ is \textit{Helly} if every pairwise-intersecting collection of hyperedges has a common vertex. The \textit{line graph} $L(H)$ of a hypergraph $H$ is the graph whose vertices are the hyperedges of $H$, with two vertices adjacent exactly when the corresponding hyperedges intersect. A graph is \textit{chordal} if every cycle of length at least four has a chord.

\begin{theorem}[Flament \cite{flament1978}, Slater \cite{slater1978}]
A hypergraph $H$ is a hypertree if and only if $H$ has the Helly property and its line graph $L(H)$ is chordal.
\end{theorem}

Thus a hypertree can be recognized by two intersection properties: the hyperedges satisfy the Helly property, and the pattern of intersections among hyperedges is chordal.

A hypergraph $H$ is \textit{linear} if any two distinct hyperedges intersect in at most one vertex. That is, for any distinct hyperedges $e,f\in E(H)$, we have $|e\cap f|\leq 1$.

A \textit{strong independent set} of a hypergraph $H$ is a subset $S\subseteq V(H)$ such that every hyperedge of $H$ contains at most one vertex of $S$.

Let $s_r(H)$ denote the number of strong independent sets of $H$ of size $r$. The \textit{strong independence polynomial} of $H$ is
\[
    I_s(H;x)=\sum_{r\geq 0}s_r(H)x^r.
\]
The coefficients of $I_s(H;x)$ form the \textit{strong independent set sequence} of $H$.

We will use several standard facts about unimodality, log-concavity, and real-rootedness later in the paper. A finite sequence $a_0,a_1,\dots,a_d$ is \textit{unimodal} if there is an index $m$ such that
\[
a_0\leq a_1\leq \cdots \leq a_m
\quad\text{and}\quad
a_m\geq a_{m+1}\geq \cdots \geq a_d,
\]
and it is \textit{log-concave} if
\[
a_i^2\geq a_{i-1}a_{i+1}
\]
for every $1\leq i\leq d-1$. A polynomial is \textit{real-rooted} if all of its roots are real. Real-rootedness is the strongest of these three properties: if a polynomial has nonnegative coefficients and is real-rooted, then its coefficient sequence is log-concave by Newton's inequalities \cite{stanley1989}, and a nonnegative log-concave sequence with no internal zeros is unimodal. Also, since $I_s(H;x)$ has nonnegative coefficients and constant term $1$, it has no nonnegative real roots. Therefore, whenever $I_s(H;x)$ is real-rooted, all of its roots are negative.

\section{Pendant-Edge Transform and Real-Rootedness}\label{sec:pendant-transform-section}

This section develops the algebraic method used throughout the paper. We first define the pendant-edge construction, then prove the pendant-edge transform formula for strong independence polynomials. The formula gives real-rootedness preservation for one or two pendant hyperedges at each vertex, and we then show that this range is sharp.

\subsection{The pendant-edge construction}\label{subsec:pendant-construction}

Let $H$ be a hypergraph with $n$ vertices.

\begin{construction}\label{con:pendant-edge}
Fix integers $a\geq 1$ and $b\geq 0$. The hypergraph $H^{[a,b]}$ is obtained from $H$ by attaching $b$ pendant hyperedges to every vertex of $H$, where each pendant hyperedge consists of one vertex from the original hypergraph $H$ together with $a$ newly added auxiliary vertices. All auxiliary vertices are distinct across all pendant hyperedges and do not belong to $V(H)$.
\end{construction}

Thus each pendant hyperedge has size $a+1$. For example, if one wants to attach $\ell$-uniform pendant hyperedges, then $a=\ell-1$.
\\
\begin{figure}[htbp]
\centering

\resizebox{0.80\textwidth}{!}{%
\tikzset{every picture/.style={line width=0.75pt}}

\begin{tikzpicture}[
    x=0.75pt,
    y=0.75pt,
    yscale=-1,
    xscale=1
]

\draw[
    fill={rgb,255:red,0;green,0;blue,0},
    fill opacity=1
][
    general shadow={
        fill=black,
        shadow xshift=37.5pt,
        shadow yshift=0pt
    }
]
(143.2,134)
.. controls (143.2,132.82) and (144.15,131.87) ..
(145.33,131.87)
.. controls (146.51,131.87) and (147.47,132.82) ..
(147.47,134)
.. controls (147.47,135.18) and (146.51,136.13) ..
(145.33,136.13)
.. controls (144.15,136.13) and (143.2,135.18) ..
(143.2,134) -- cycle;

\draw[
    fill={rgb,255:red,0;green,0;blue,0},
    fill opacity=1
]
(243.2,134)
.. controls (243.2,132.82) and (244.15,131.87) ..
(245.33,131.87)
.. controls (246.51,131.87) and (247.47,132.82) ..
(247.47,134)
.. controls (247.47,135.18) and (246.51,136.13) ..
(245.33,136.13)
.. controls (244.15,136.13) and (243.2,135.18) ..
(243.2,134) -- cycle;

\draw
(125.33,134)
.. controls (125.33,125.64) and (156.67,118.86) ..
(195.33,118.86)
.. controls (233.99,118.86) and (265.33,125.64) ..
(265.33,134)
.. controls (265.33,142.36) and (233.99,149.14) ..
(195.33,149.14)
.. controls (156.67,149.14) and (125.33,142.36) ..
(125.33,134) -- cycle;

\draw[draw opacity=0]
(295.33,149)
.. controls (256.71,149) and (225.4,142.28) ..
(225.4,134)
.. controls (225.4,125.72) and (256.71,119) ..
(295.33,119)
-- (295.33,134) -- cycle;

\draw
(295.33,149)
.. controls (256.71,149) and (225.4,142.28) ..
(225.4,134)
.. controls (225.4,125.72) and (256.71,119) ..
(295.33,119);

\draw[
    fill={rgb,255:red,0;green,0;blue,0},
    fill opacity=1
]
(497.47,134)
.. controls (497.47,135.18) and (496.51,136.13) ..
(495.33,136.13)
.. controls (494.15,136.13) and (493.2,135.18) ..
(493.2,134)
.. controls (493.2,132.82) and (494.15,131.87) ..
(495.33,131.87)
.. controls (496.51,131.87) and (497.47,132.82) ..
(497.47,134) -- cycle;

\draw[
    fill={rgb,255:red,0;green,0;blue,0},
    fill opacity=1
][
    general shadow={
        fill=black,
        shadow xshift=37.5pt,
        shadow yshift=0pt
    }
]
(397.47,134)
.. controls (397.47,135.18) and (396.51,136.13) ..
(395.33,136.13)
.. controls (394.15,136.13) and (393.2,135.18) ..
(393.2,134)
.. controls (393.2,132.82) and (394.15,131.87) ..
(395.33,131.87)
.. controls (396.51,131.87) and (397.47,132.82) ..
(397.47,134) -- cycle;

\draw
(515.33,134)
.. controls (515.33,142.36) and (483.99,149.14) ..
(445.33,149.14)
.. controls (406.67,149.14) and (375.33,142.36) ..
(375.33,134)
.. controls (375.33,125.64) and (406.67,118.86) ..
(445.33,118.86)
.. controls (483.99,118.86) and (515.33,125.64) ..
(515.33,134) -- cycle;

\draw[draw opacity=0]
(345.8,119.6)
.. controls (384.42,119.6) and (415.72,126.32) ..
(415.72,134.6)
.. controls (415.72,142.88) and (384.42,149.6) ..
(345.8,149.6)
-- (345.8,134.6) -- cycle;

\draw
(345.8,119.6)
.. controls (384.42,119.6) and (415.72,126.32) ..
(415.72,134.6)
.. controls (415.72,142.88) and (384.42,149.6) ..
(345.8,149.6);

\draw[
    fill={rgb,255:red,0;green,0;blue,0},
    fill opacity=1
][
    general shadow={
        fill=black,
        shadow xshift=11.25pt,
        shadow yshift=0pt
    }
]
(304.33,134)
.. controls (304.33,133.45) and (304.78,133) ..
(305.33,133)
.. controls (305.89,133) and (306.33,133.45) ..
(306.33,134)
.. controls (306.33,134.55) and (305.89,135) ..
(305.33,135)
.. controls (304.78,135) and (304.33,134.55) ..
(304.33,134) -- cycle;

\draw[
    fill={rgb,255:red,0;green,0;blue,0},
    fill opacity=1
]
(334.33,134)
.. controls (334.33,133.45) and (334.78,133) ..
(335.33,133)
.. controls (335.89,133) and (336.33,133.45) ..
(336.33,134)
.. controls (336.33,134.55) and (335.89,135) ..
(335.33,135)
.. controls (334.78,135) and (334.33,134.55) ..
(334.33,134) -- cycle;

\draw[
    fill={rgb,255:red,0;green,0;blue,0},
    fill opacity=1
][
    general shadow={
        fill=black,
        shadow xshift=37.5pt,
        shadow yshift=0pt
    }
]
(143.2,334.4)
.. controls (143.2,333.22) and (144.15,332.27) ..
(145.33,332.27)
.. controls (146.51,332.27) and (147.47,333.22) ..
(147.47,334.4)
.. controls (147.47,335.58) and (146.51,336.53) ..
(145.33,336.53)
.. controls (144.15,336.53) and (143.2,335.58) ..
(143.2,334.4) -- cycle;

\draw[
    fill={rgb,255:red,0;green,0;blue,0},
    fill opacity=1
]
(243.2,334.4)
.. controls (243.2,333.22) and (244.15,332.27) ..
(245.33,332.27)
.. controls (246.51,332.27) and (247.47,333.22) ..
(247.47,334.4)
.. controls (247.47,335.58) and (246.51,336.53) ..
(245.33,336.53)
.. controls (244.15,336.53) and (243.2,335.58) ..
(243.2,334.4) -- cycle;

\draw
(125.33,334.4)
.. controls (125.33,326.04) and (156.67,319.26) ..
(195.33,319.26)
.. controls (233.99,319.26) and (265.33,326.04) ..
(265.33,334.4)
.. controls (265.33,342.76) and (233.99,349.54) ..
(195.33,349.54)
.. controls (156.67,349.54) and (125.33,342.76) ..
(125.33,334.4) -- cycle;

\draw[draw opacity=0]
(295.33,349.4)
.. controls (256.71,349.4) and (225.4,342.68) ..
(225.4,334.4)
.. controls (225.4,326.12) and (256.71,319.4) ..
(295.33,319.4)
-- (295.33,334.4) -- cycle;

\draw
(295.33,349.4)
.. controls (256.71,349.4) and (225.4,342.68) ..
(225.4,334.4)
.. controls (225.4,326.12) and (256.71,319.4) ..
(295.33,319.4);

\draw[
    fill={rgb,255:red,0;green,0;blue,0},
    fill opacity=1
]
(497.47,334.4)
.. controls (497.47,335.58) and (496.51,336.53) ..
(495.33,336.53)
.. controls (494.15,336.53) and (493.2,335.58) ..
(493.2,334.4)
.. controls (493.2,333.22) and (494.15,332.27) ..
(495.33,332.27)
.. controls (496.51,332.27) and (497.47,333.22) ..
(497.47,334.4) -- cycle;

\draw[
    fill={rgb,255:red,0;green,0;blue,0},
    fill opacity=1
][
    general shadow={
        fill=black,
        shadow xshift=37.5pt,
        shadow yshift=0pt
    }
]
(397.47,334.4)
.. controls (397.47,335.58) and (396.51,336.53) ..
(395.33,336.53)
.. controls (394.15,336.53) and (393.2,335.58) ..
(393.2,334.4)
.. controls (393.2,333.22) and (394.15,332.27) ..
(395.33,332.27)
.. controls (396.51,332.27) and (397.47,333.22) ..
(397.47,334.4) -- cycle;

\draw
(515.33,334.4)
.. controls (515.33,342.76) and (483.99,349.54) ..
(445.33,349.54)
.. controls (406.67,349.54) and (375.33,342.76) ..
(375.33,334.4)
.. controls (375.33,326.04) and (406.67,319.26) ..
(445.33,319.26)
.. controls (483.99,319.26) and (515.33,326.04) ..
(515.33,334.4) -- cycle;

\draw[draw opacity=0]
(345.33,319)
.. controls (383.95,319) and (415.26,325.72) ..
(415.26,334)
.. controls (415.26,342.28) and (383.95,349) ..
(345.33,349)
-- (345.33,334) -- cycle;

\draw
(345.33,319)
.. controls (383.95,319) and (415.26,325.72) ..
(415.26,334)
.. controls (415.26,342.28) and (383.95,349) ..
(345.33,349);

\draw[
    fill={rgb,255:red,0;green,0;blue,0},
    fill opacity=1
][
    general shadow={
        fill=black,
        shadow xshift=11.25pt,
        shadow yshift=0pt
    }
]
(304.33,334.4)
.. controls (304.33,333.85) and (304.78,333.4) ..
(305.33,333.4)
.. controls (305.89,333.4) and (306.33,333.85) ..
(306.33,334.4)
.. controls (306.33,334.95) and (305.89,335.4) ..
(305.33,335.4)
.. controls (304.78,335.4) and (304.33,334.95) ..
(304.33,334.4) -- cycle;

\draw[
    fill={rgb,255:red,0;green,0;blue,0},
    fill opacity=1
]
(334.33,334.4)
.. controls (334.33,333.85) and (334.78,333.4) ..
(335.33,333.4)
.. controls (335.89,333.4) and (336.33,333.85) ..
(336.33,334.4)
.. controls (336.33,334.95) and (335.89,335.4) ..
(335.33,335.4)
.. controls (334.78,335.4) and (334.33,334.95) ..
(334.33,334.4) -- cycle;

\draw
(245.33,354)
.. controls (236.97,354) and (230.19,322.66) ..
(230.19,284)
.. controls (230.19,245.34) and (236.97,214) ..
(245.33,214)
.. controls (253.7,214) and (260.48,245.34) ..
(260.48,284)
.. controls (260.48,322.66) and (253.7,354) ..
(245.33,354) -- cycle;

\draw
(195.33,354)
.. controls (186.97,354) and (180.19,322.66) ..
(180.19,284)
.. controls (180.19,245.34) and (186.97,214) ..
(195.33,214)
.. controls (203.7,214) and (210.48,245.34) ..
(210.48,284)
.. controls (210.48,322.66) and (203.7,354) ..
(195.33,354) -- cycle;

\draw
(145.33,354)
.. controls (136.97,354) and (130.19,322.66) ..
(130.19,284)
.. controls (130.19,245.34) and (136.97,214) ..
(145.33,214)
.. controls (153.7,214) and (160.48,245.34) ..
(160.48,284)
.. controls (160.48,322.66) and (153.7,354) ..
(145.33,354) -- cycle;

\draw
(495.48,354)
.. controls (487.11,354) and (480.33,322.66) ..
(480.33,284)
.. controls (480.33,245.34) and (487.11,214) ..
(495.48,214)
.. controls (503.84,214) and (510.62,245.34) ..
(510.62,284)
.. controls (510.62,322.66) and (503.84,354) ..
(495.48,354) -- cycle;

\draw
(445.48,354)
.. controls (437.11,354) and (430.33,322.66) ..
(430.33,284)
.. controls (430.33,245.34) and (437.11,214) ..
(445.48,214)
.. controls (453.84,214) and (460.62,245.34) ..
(460.62,284)
.. controls (460.62,322.66) and (453.84,354) ..
(445.48,354) -- cycle;

\draw
(395.48,354)
.. controls (387.11,354) and (380.33,322.66) ..
(380.33,284)
.. controls (380.33,245.34) and (387.11,214) ..
(395.48,214)
.. controls (403.84,214) and (410.62,245.34) ..
(410.62,284)
.. controls (410.62,322.66) and (403.84,354) ..
(395.48,354) -- cycle;

\fill (145.33,284) circle (2.13pt);
\fill (145.33,234) circle (2.13pt);

\fill (195.33,284) circle (2.13pt);
\fill (195.33,234) circle (2.13pt);

\fill (245.33,284) circle (2.13pt);
\fill (245.33,234) circle (2.13pt);

\fill (395.33,284) circle (2.13pt);
\fill (395.33,234) circle (2.13pt);

\fill (445.33,234) circle (2.13pt);
\fill (445.33,284) circle (2.13pt);

\fill (495.33,284) circle (2.13pt);
\fill (495.33,234) circle (2.13pt);

\draw (320.33,164) -- (320.45,202.42);

\draw[
    shift={(320.45,204.42)},
    rotate=269.83,
    line width=0.75pt
]
(10.93,-4.9)
.. controls (6.95,-2.3) and (3.31,-0.67) ..
(0,0)
.. controls (3.31,0.67) and (6.95,2.3) ..
(10.93,4.9);

\draw
(534.33,120.4)
node[
    anchor=north west,
    inner sep=0.75pt,
    font=\normalsize
]
{$P_{n,3}$};

\draw
(534.33,318.4)
node[
    anchor=north west,
    inner sep=0.75pt,
    font=\normalsize
]
{$P_{n,3}^{[2,1]}$};

\end{tikzpicture}
}

\caption{The transformation from an $n$-spined $3$-uniform linear hyperpath \(P_{n,3}\) to \(P_{n,3}^{[2,1]}\).}
\label{fig:transform}

\end{figure}
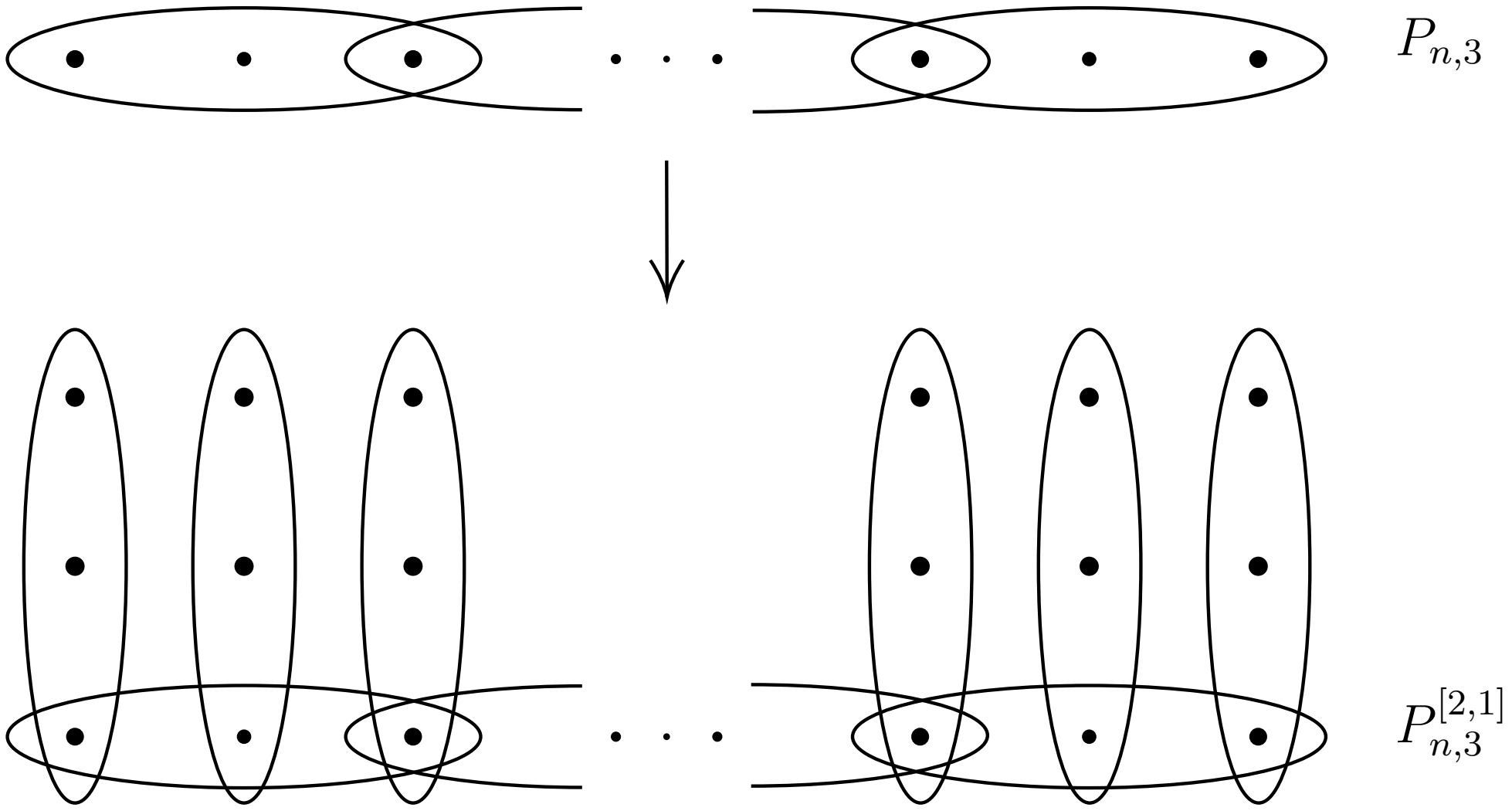

This construction generalizes the graph leaf-extension construction. In the graph case, a pendant edge contains one vertex from the original graph and one new leaf. In the hypergraph setting, a pendant hyperedge contains one vertex from the original hypergraph and $a$ newly added auxiliary vertices.

\subsection{The pendant-edge transform formula}\label{subsec:transform-formula}

\begin{theorem}[Hypergraph pendant-edge transform]\label{thm:pendant-transform}
Let $H$ be a hypergraph with $n$ vertices. Then
\[
I_s(H^{[a,b]};x) = (1+ax)^{bn}
I_s\left(H;\frac{x}{(1+ax)^b}\right).
\]
\end{theorem}

\begin{proof}
We first count strong independent sets of $H^{[a,b]}$ of a fixed size.

Let $T$ be a strong independent set of $H^{[a,b]}$ of size $k$, and define $S=T\cap V(H)$. Then $S$ is the set of vertices from the original hypergraph $H$ that belong to $T$. Since $T$ is a strong independent set of $H^{[a,b]}$, the set $S$ must be a strong independent set of the original hypergraph $H$.

Suppose $|S|=j$. There are $s_j(H)$ ways to choose $S$. Once $S$ is fixed, all pendant hyperedges attached to vertices in $S$ are unavailable: if a vertex of the original hypergraph $H$ belongs to $T$, then no auxiliary vertex from any pendant hyperedge incident to that vertex may also belong to $T$.

The $n-j$ vertices of the original hypergraph $H$ that are not part of $T$ still have their attached pendant hyperedges available. Since each vertex of $H$ has $b$ pendant hyperedges attached to it, the total number of available pendant hyperedges is $b(n-j)$.

Since $T$ has total size $k$ and already contains the $j$ vertices of $S$, it must contain exactly $k-j$ auxiliary vertices. Because $T$ is strongly independent, no two of these auxiliary vertices may come from the same pendant hyperedge. Thus we first choose which $k-j$ available pendant hyperedges contribute an auxiliary vertex. This can be done in
\[
\binom{b(n-j)}{k-j}
\]
ways. For each chosen pendant hyperedge, there are $a$ choices for which auxiliary vertex to include. This gives the factor $a^{k-j}$.

Therefore, using the convention that binomial coefficients are zero when the lower index is outside the allowed range, we have
\[
s_k(H^{[a,b]}) = \sum_{j=0}^k s_j(H) \binom{b(n-j)}{k-j} a^{k-j}.
\]

We now multiply both sides by $x^k$ and sum over all $k \geq 0$:
\[
\begin{aligned}
I_s(H^{[a,b]};x)
&=
\sum_{k\geq 0}
\sum_{j=0}^k
s_j(H)
\binom{b(n-j)}{k-j}
a^{k-j}
x^k \\
&=
\sum_{j\geq 0}
s_j(H)x^j
\sum_{k\geq j}
\binom{b(n-j)}{k-j}
a^{k-j}
x^{k-j} \\
&=
\sum_{j\geq 0}
s_j(H)x^j
\sum_{q\geq 0}
\binom{b(n-j)}{q}
a^{q}
x^{q}.
\end{aligned}
\]

By the binomial theorem, the inner sum simplifies to $(1+ax)^{b(n-j)}$. Substituting this into the expression above, we obtain
\[
\sum_{j\geq 0}
s_j(H)x^j(1+ax)^{b(n-j)}
=
(1+ax)^{bn}
\sum_{j\geq 0}
s_j(H)
\left(\frac{x}{(1+ax)^b}\right)^j.
\]
This is exactly
\[
(1+ax)^{bn} I_s\left(H;\frac{x}{(1+ax)^b}\right).
\]

This proves the pendant-edge transform formula.
\end{proof}

When $a=1$, the pendant-edge transform recovers an ordinary graph construction: each pendant hyperedge is a pendant edge with one new leaf. Specifically, if $H=P_n$ is a path, then $P_n^{[1,b]}$ is the graph obtained by attaching $b$ leaves to every vertex of $P_n$. This is a regular caterpillar, placing the construction inside the graph-theoretic study of caterpillars and related tree families, including work of Galvin and Hilyard \cite{galvinhilyard2018}, Wang and Zhu \cite{wangzhu2011}, and Zhu and Chen \cite{zhuchen2019}.

\subsection{Real-rootedness preservation}\label{subsec:real-rooted-preservation}

The pendant-edge transform formula gives a direct real-rootedness result when $b=1$ or $b=2$.

\begin{theorem}[Real-rootedness preservation]\label{thm:real-rooted-preservation}
Suppose $I_s(H;x)$ is real-rooted. Then $I_s(H^{[a,1]};x)$ and $I_s(H^{[a,2]};x)$ are real-rooted.
\end{theorem}

\begin{proof}
Since $I_s(H;x)$ has nonnegative coefficients and constant term $1$, all real roots of $I_s(H;x)$ are negative. Since $I_s(H;x)$ is assumed to be real-rooted, we may write
\[
I_s(H;x)=C\prod_{m=1}^{\alpha}(x-x_m),
\]
where each $x_m \in \mathbb{R}$ and $x_m<0$.

By Theorem~\ref{thm:pendant-transform}, we have
\[
I_s(H^{[a,b]};x) = (1+ax)^{bn}
I_s\left(H;\frac{x}{(1+ax)^b}\right).
\]
Substituting the factorization of $I_s(H;x)$ gives
\[
\begin{aligned}
I_s(H^{[a,b]};x) 
&= 
C(1+ax)^{bn}
\prod_{m=1}^{\alpha}
\left(
\frac{x}{(1+ax)^b}-x_m
\right) \\
&=
C(1+ax)^{b(n-\alpha)}
\prod_{m=1}^{\alpha}
\left(
x-x_m(1+ax)^b
\right).
\end{aligned}
\]
Here, $\alpha=\deg I_s(H;x)\leq |V(H)|=n$, so the exponent $b(n-\alpha)$ is nonnegative. The factor $(1+ax)^{b(n-\alpha)}$ has only the real root $x=-1/a$. It remains to analyze the factors
\begin{equation}\label{eq:transformed-factor}
    x-x_m(1+ax)^b.
\end{equation}
If $b=1$, then
\[
x-x_m(1+ax) = (1-ax_m)x-x_m,
\]
which is linear. Hence each factor has a real root.

If $b=2$, then the relevant factor is $x-x_m(1+ax)^2$. Expanding, we get
\[
x-x_m(1+2ax+a^2x^2) = (-a^2x_m)x^2 + (1-2ax_m)x - x_m.
\]
The discriminant is
\[
\begin{aligned}
(1-2ax_m)^2-4(-a^2x_m)(-x_m) 
&=
(1-2ax_m)^2-4a^2x_m^2 \\
&=
1-4ax_m.
\end{aligned}
\]
Since $a\geq 1$ and $x_m<0$, we have $1-4ax_m>0$. Therefore each quadratic factor has two real roots.

Thus, for $b=1$ and $b=2$, all factors introduced by the pendant-edge transform are real-rooted. Hence $I_s(H^{[a,1]};x)$ and $I_s(H^{[a,2]};x)$ are real-rooted.
\end{proof}

In the graph case $a=1$, Theorem~\ref{thm:real-rooted-preservation} gives the stronger conclusion of real-rootedness for the subfamily of regular caterpillars with $b=1$ or $b=2$. Indeed, since paths are claw-free, the Chudnovsky-Seymour theorem implies that the independence polynomial $I(P_n;x)$ of a path is real-rooted \cite[1.1]{chudnovskyseymour2007}. Therefore, Theorem~\ref{thm:real-rooted-preservation} implies that
\[
    I(P_n^{[1,1]};x) \quad \text{and} \quad I(P_n^{[1,2]};x)
\]
are real-rooted, and hence log-concave and unimodal.

In the next subsection, we show that Theorem~\ref{thm:real-rooted-preservation} is not true when $b \geq 3$.

\subsection{Sharpness of the real-rootedness result}\label{subsec:sharpness}

Theorem~\ref{thm:real-rooted-preservation} shows that real-rootedness is preserved when $b=1$ or $b=2$. We now show that this range is sharp in a strong sense: for $b\geq 3$, the pendant-edge transform does not preserve real-rootedness for any positive-degree real-rooted strong independence polynomial.

Recall from the proof of Theorem~\ref{thm:real-rooted-preservation} that each original negative root $x_m<0$ gives a transformed factor of the form \eqref{eq:transformed-factor}. We first show that this factor is not real-rooted when $b\geq 3$.

\begin{lemma}\label{lem:factor-failure}
Let $a>0$, let $x_m<0$, and let $b\geq 3$. Then the polynomial
\[
p_b(x)=x-x_m(1+ax)^b
\]
is not real-rooted.
\end{lemma}

\begin{proof}
We analyze the rational function
\[
    \phi_b(x)=\frac{x}{(1+ax)^b}.
\]
We use two standard facts from single-variable calculus: the Intermediate Value Theorem, and the increasing/decreasing function theorem, which says that a differentiable function with positive derivative on an interval is increasing there, while a differentiable function with negative derivative on an interval is decreasing there.

The point $x=-1/a$ is not in the domain of $\phi_b$. However,
\[
    p_b(-1/a)=-1/a\neq 0,
\]
so $x=-1/a$ is not a root of $p_b(x)$.

For any $x\neq -1/a$, the equation $p_b(x)=0$ is equivalent to
\[
    x-x_m(1+ax)^b=0.
\]
Since $(1+ax)^b\neq 0$ for $x\neq -1/a$, this is equivalent to
\[
    \frac{x}{(1+ax)^b}=x_m.
\]
Thus the real roots of $p_b(x)$ are exactly the real solutions of
\[
    \phi_b(x)=x_m.
\]
Since $x_m<0$, we count the real solutions of this equation on the intervals determined by the point $x=-1/a$. On each interval, the endpoint limits will show whether a solution exists, and the sign of $\phi_b'(x)$ will show whether that solution is unique.

First consider the interval $(-1/a,0)$. On this interval, $x<0$ and $1+ax>0$, so $\phi_b(x)<0$. Also,
\[
    \lim_{x\to(-1/a)^+}\phi_b(x)=-\infty
    \quad\text{and}\quad
    \lim_{x\to 0^-}\phi_b(x)=0.
\]
These limits show that $\phi_b$ takes values below $x_m$ and also values above $x_m$ on $(-1/a,0)$, since $x_m<0$. More explicitly, there exist points $r_1,r_2\in(-1/a,0)$ such that
\[
    \phi_b(r_1)<x_m<\phi_b(r_2).
\]
Because $\phi_b$ is continuous on the closed interval $[r_1,r_2]$, the Intermediate Value Theorem implies that the equation
\[
    \phi_b(x)=x_m
\]
has at least one solution in $(r_1,r_2)\subseteq(-1/a,0)$.

It remains to show that this solution is unique. We compute
\[
    \phi_b'(x)=\frac{1-a(b-1)x}{(1+ax)^{b+1}}.
\]
On $(-1/a,0)$, the numerator is positive because $x<0$, and the denominator is positive because $1+ax>0$. Hence $\phi_b'(x)>0$ on $(-1/a,0)$. Therefore, by the increasing/decreasing function theorem, $\phi_b$ is strictly increasing on $(-1/a,0)$. Thus the solution in $(-1/a,0)$ is unique.

There are no solutions on $(0,\infty)$, because on that interval $x>0$ and $1+ax>0$, so $\phi_b(x)>0$, whereas $x_m<0$.

It remains to consider the interval $(-\infty,-1/a)$.

\medskip

\noindent\textbf{Case 1: $b$ is odd.}

Suppose $b$ is odd and $b\geq 3$. On $(-\infty,-1/a)$, we have $x<0$ and $1+ax<0$. Since $b$ is odd, $(1+ax)^b<0$. Therefore
\[
    \phi_b(x)=\frac{x}{(1+ax)^b}>0
\]
on $(-\infty,-1/a)$. Since $x_m<0$, the equation $\phi_b(x)=x_m$ has no solution on this interval.

Combining this with the previous analysis, when $b$ is odd, the polynomial $p_b(x)$ has exactly one real root.

\medskip

\noindent\textbf{Case 2: $b$ is even.}

Suppose $b$ is even. Since $b\geq 3$, this means $b\geq 4$. On $(-\infty,-1/a)$, we have $x<0$ and $1+ax<0$. Since $b$ is even, $(1+ax)^b>0$. Therefore $\phi_b(x)<0$ on this interval.

Also,
\[
    \lim_{x\to-\infty}\phi_b(x)=0^-
    \quad\text{and}\quad
    \lim_{x\to(-1/a)^-}\phi_b(x)=-\infty.
\]
These limits show that $\phi_b$ takes values on both sides of $x_m$. More explicitly, there exist points $s_1,s_2\in(-\infty,-1/a)$ such that
\[
    \phi_b(s_1)>x_m>\phi_b(s_2).
\]
Because $\phi_b$ is continuous on the closed interval with endpoints $s_1$ and $s_2$, the Intermediate Value Theorem implies that the equation
\[
    \phi_b(x)=x_m
\]
has at least one solution between $s_1$ and $s_2$.

It remains to show that this solution is unique. On $(-\infty,-1/a)$, the numerator of $\phi_b'(x)$ is positive because $x<0$. Since $b$ is even, $b+1$ is odd; and since $1+ax<0$, the denominator of $\phi_b'(x)$ is negative. Hence $\phi_b'(x)<0$ on $(-\infty,-1/a)$. Therefore, by the increasing/decreasing function theorem, $\phi_b$ is strictly decreasing on $(-\infty,-1/a)$. Thus the solution in $(-\infty,-1/a)$ is unique.

Combining this with the previous analysis, when $b$ is even, the polynomial $p_b(x)$ has exactly two real roots: one in $(-\infty,-1/a)$ and one in $(-1/a,0)$.

\medskip

Finally, these real roots are simple. Indeed, for $x\neq -1/a$, we have
\[
    p_b(x)=(1+ax)^b(\phi_b(x)-x_m).
\]
If $r$ is a real root of $p_b(x)$, then $\phi_b(r)=x_m$ and $r\neq -1/a$. Differentiating the displayed identity and evaluating at $r$ gives
\[
    p_b'(r)=(1+ar)^b\phi_b'(r).
\]
The factor $(1+ar)^b$ is nonzero because $r\neq -1/a$, and $\phi_b'(r)\neq 0$ on the intervals where roots occur. Hence $p_b'(r)\neq 0$, so every real root has multiplicity one.

Since $x_m<0$ and $a>0$, the leading coefficient of $p_b(x)$ is $-x_ma^b\neq 0$, so $p_b(x)$ has degree $b$. If $b$ is odd, then $p_b(x)$ has exactly one real root counted with multiplicity. If $b$ is even, then $p_b(x)$ has exactly two real roots counted with multiplicity. In either case, since $b\geq 3$, the number of real roots counted with multiplicity is smaller than the degree of $p_b(x)$. Therefore $p_b(x)$ cannot be real-rooted.
\end{proof}

\begin{theorem}[Sharpness for $b\geq 3$]\label{thm:sharpness}
Let $a>0$ and $b\geq 3$. Let $H$ be a hypergraph such that $I_s(H;x)$ is real-rooted and has positive degree. Then $I_s(H^{[a,b]};x)$ is not real-rooted.
\end{theorem}

\begin{proof}
Since $I_s(H;x)$ has nonnegative coefficients and constant term $1$, every real root of $I_s(H;x)$ must be negative. Since $I_s(H;x)$ is assumed to be real-rooted and has positive degree, we may write
\[
I_s(H;x)=C\prod_{m=1}^{\alpha}(x-x_m),
\]
where $\alpha\geq 1$ and each $x_m<0$.

By Theorem~\ref{thm:pendant-transform}, we have
\[
I_s(H^{[a,b]};x)=(1+ax)^{bn}
I_s\left(H;\frac{x}{(1+ax)^b}\right).
\]
Substituting the factorization of $I_s(H;x)$ gives
\[
\begin{aligned}
I_s(H^{[a,b]};x)
&=
C(1+ax)^{bn}
\prod_{m=1}^{\alpha}
\left(
\frac{x}{(1+ax)^b}-x_m
\right) \\
&=
C(1+ax)^{b(n-\alpha)}
\prod_{m=1}^{\alpha}
\left(
x-x_m(1+ax)^b
\right).
\end{aligned}
\]

Choose one root $x_m$ of $I_s(H;x)$. Since $x_m<0$ and $b\geq 3$, Lemma~\ref{lem:factor-failure} implies that
\[
    x-x_m(1+ax)^b
\]
is not real-rooted. Hence this factor has at least one nonreal root, say $z\in\mathbb{C}\setminus\mathbb{R}$.

Substituting $x=z$ into the displayed factorization above makes this factor equal to zero. Hence the entire product is zero.

Therefore $I_s(H^{[a,b]};x)$ has a nonreal root, and so it is not real-rooted.
\end{proof}

Thus, for $b\geq 3$, the pendant-edge transform does not preserve real-rootedness for any positive-degree real-rooted strong independence polynomial. This shows that the preservation theorem for $b=1$ and $b=2$ is sharp.

\section{Application to Linear Hyperpaths}\label{sec:linear-hyperpaths}

We now apply the pendant-edge transform to linear hyperpaths, using a known real-rootedness result of Galvin and Sharpe \cite{galvinsharpe2026} as the starting point. Recall that a hypergraph is $\ell$-uniform if every hyperedge has size $\ell$. Let $P_{n,\ell}$ denote the $\ell$-uniform linear hyperpath, where $n$ denotes the number of hyperedges in the hyperpath.

We will use the following real-rootedness result as the starting point for the pendant-edge transform.

\begin{theorem}[Galvin-Sharpe \cite{galvinsharpe2026}]\label{thm:galvin-sharpe-hyperpaths}
The strong independence polynomial $I_s(P_{n,\ell};x)$ is real-rooted.
\end{theorem}

A pendant $\ell$-hyperedge contains one vertex from the original hyperpath and $\ell-1$ newly added auxiliary vertices, so in the notation above we take $a=\ell-1$. Define $P_{n,\ell}^{[\ell-1,b]}$ to be the hypergraph obtained from $P_{n,\ell}$ by attaching $b$ pendant $\ell$-hyperedges to every vertex. This is exactly the kind of uniform pendant-edge extension handled by the pendant-edge transform formula, so the Galvin-Sharpe theorem can be used as the starting real-rooted family.

\begin{lemma}\label{lem:linear-hyperpath-extension}
For every $b\geq 0$, the hypergraph $P_{n,\ell}^{[\ell-1,b]}$ is still a linear hypertree.
\end{lemma}

\begin{proof}
We first check linearity. The original hyperpath $P_{n,\ell}$ is linear, meaning that any two of its hyperedges intersect in at most one vertex. Each new pendant hyperedge is attached at exactly one vertex of the original hyperpath and has all other vertices new. Therefore, a pendant hyperedge intersects the original hyperpath only in its attachment vertex. Two different pendant hyperedges also intersect in at most one vertex: if they are attached to different original vertices, then they are disjoint, and if they are attached to the same original vertex, then they intersect exactly in that original vertex. Hence any two hyperedges of $P_{n,\ell}^{[\ell-1,b]}$ intersect in at most one vertex, so the resulting hypergraph is linear.

We next check that the resulting hypergraph is a hypertree. A hyperpath is a hypertree, so it has an underlying ordinary tree whose vertex set is the vertex set of $P_{n,\ell}$ and such that each hyperedge induces a connected subtree. For every new pendant hyperedge, we enlarge this underlying tree by adding its new auxiliary vertices as leaves attached to the corresponding attachment vertex. Then the vertices of each new pendant hyperedge form a star centered at the attachment vertex, which is connected. The original hyperedges remain connected because the original underlying tree has only been enlarged by adding leaves. Therefore the enlarged hypergraph is still a hypertree.
\end{proof}

Thus attaching pendant $\ell$-hyperedges at every vertex of a linear hyperpath preserves both linearity and the hypertree property. Combining this structural observation with the Galvin-Sharpe theorem and the pendant-edge transform gives the following corollary.

\begin{corollary}\label{cor:linear-hyperpath-pendant}
For $b=1$ and $b=2$, the strong independence polynomial $I_s(P_{n,\ell}^{[\ell-1,b]};x)$ is real-rooted.
\end{corollary}

\begin{proof}
By Theorem~\ref{thm:galvin-sharpe-hyperpaths}, the polynomial $I_s(P_{n,\ell};x)$ is real-rooted. Applying Theorem~\ref{thm:real-rooted-preservation} to the hypergraph $H=P_{n,\ell}$ with $a=\ell-1$, we obtain that
\[
    I_s(P_{n,\ell}^{[\ell-1,1]};x)
    \quad \text{and} \quad
    I_s(P_{n,\ell}^{[\ell-1,2]};x)
\]
are real-rooted.
\end{proof}

Since real-rootedness implies log-concavity, and log-concavity implies unimodality for nonnegative sequences with no internal zeros, Corollary~\ref{cor:linear-hyperpath-pendant} gives a pendant-edge extension of Galvin-Sharpe's linear hyperpath result. These extensions form a family of hypercaterpillar-like linear hypertrees with log-concave and unimodal strong independent set sequences.

\section{Clique Graphs and Degree-Two Hypergraphs}\label{sec:clique-graphs} 

We now focus on a second method for proving real-rootedness of strong independence polynomials. This method translates strong independent sets of a hypergraph into ordinary independent sets of a graph.

A \textit{claw} is a copy of $K_{1,3}$. In other words, a claw consists of one center vertex adjacent to three leaves, where the three leaves are pairwise nonadjacent. A graph is \textit{claw-free} if it does not contain a claw as an induced subgraph.

\begin{figure}[htbp]
    \centering

    \resizebox{0.60\textwidth}{!}{%
    \begin{tikzpicture}[
        x=0.75pt,
        y=0.75pt,
        yscale=-1,
        xscale=1,
        line width=0.75pt
    ]


    \draw (82.55,118.52) -- (161.87,78.87);
    \draw (82.55,118.52) -- (161.87,158.18);

    \draw[red]
        (161.87,158.18) -- (161.87,78.87);

    \draw[red]
        (161.87,158.18) -- (241.18,78.87);

    \draw[red]
        (161.87,158.18) -- (241.18,158.18);

    \fill (82.55,118.52) circle (2.82pt);
    \fill (161.87,78.87) circle (2.82pt);
    \fill (161.87,158.18) circle (2.82pt);
    \fill (241.18,78.87) circle (2.82pt);
    \fill (241.18,158.18) circle (2.82pt);

    \node[
        anchor=north west,
        inner sep=0.75pt,
        font=\small
    ] at (78,176)
    {a) contains an induced claw (in red)};


    \draw (342.13,158.87) -- (402.13,118.87);
    \draw (402.13,118.87) -- (462.13,158.87);
    \draw (402.13,48.87) -- (402.13,118.87);
    \draw (402.13,48.87) -- (342.13,158.87);
    \draw (402.13,48.87) -- (462.13,158.87);
    \draw (342.13,158.87) -- (462.13,158.87);

    \fill (342.13,158.87) circle (2.13pt);
    \fill (462.13,158.87) circle (2.13pt);
    \fill (402.13,118.87) circle (2.13pt);
    \fill (402.13,48.87) circle (2.13pt);

    \node[
        anchor=north west,
        inner sep=0.75pt,
        font=\small
    ] at (348,176)
    {b) claw-free graph};

    \end{tikzpicture}%
    }

    \caption{Examples illustrating the claw-free property.}
    \label{fig:claw-free-comparison}
\end{figure}
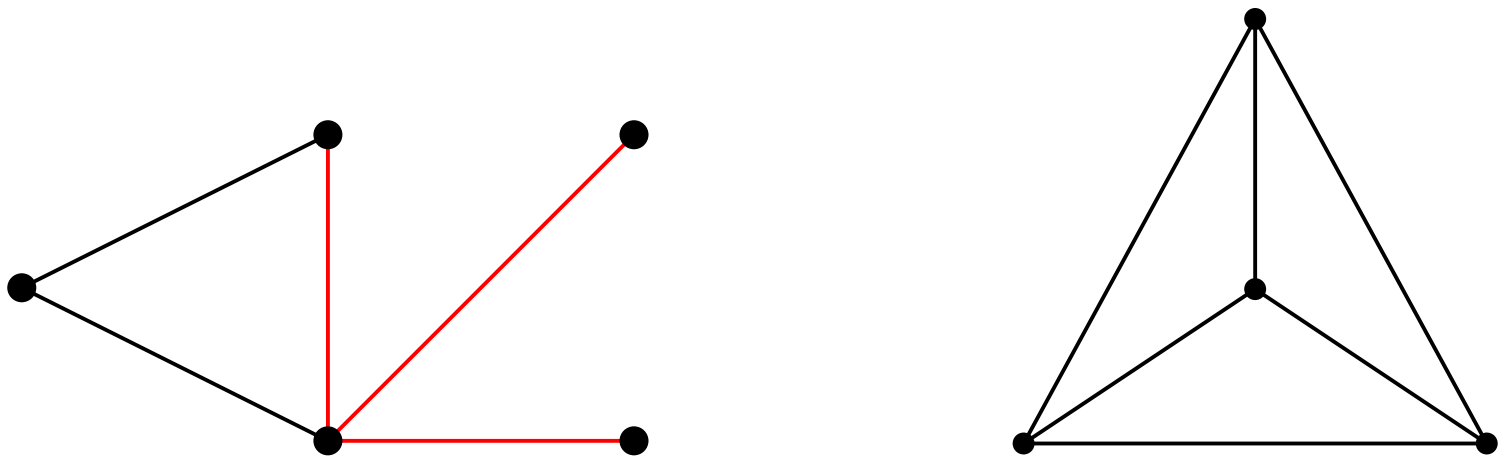

Let $H$ be a hypergraph. The \textit{clique graph} $K(H)$ is the ordinary graph with vertex set $V(H)$ in which two distinct vertices are adjacent if and only if they lie together in some hyperedge of $H$. Equivalently, $K(H)$ is obtained from $H$ by replacing every hyperedge with a clique on the same vertex set. This graph is also often called the $2$-section of $H$, and related graph representations appear in Agnarsson and Halldórsson \cite{agnarssonhalldorsson2005}.

For a vertex $v\in V(H)$, let $d_H(v)$ denote the number of hyperedges of $H$ containing $v$. We call $d_H(v)$ the \textit{hyperedge-degree} of $v$.

The clique graph construction is useful because strong independent sets of $H$ are exactly ordinary independent sets of $K(H)$. Indeed, a subset $S\subseteq V(H)$ is strongly independent in $H$ if and only if no hyperedge of $H$ contains two vertices of $S$. This is equivalent to saying that no two vertices of $S$ are adjacent in the clique graph $K(H)$. Therefore, we have that the corresponding independence polynomials are equal:
\[
    I_s(H;x)=I(K(H);x).
\]

We will use this equality together with the following theorem of Chudnovsky and Seymour.

\begin{theorem}[Chudnovsky-Seymour {\cite[1.1]{chudnovskyseymour2007}}]\label{thm:chudnovsky-seymour}
If $G$ is claw-free, then $I(G;x)$ is real-rooted.
\end{theorem}

\begin{proposition}[General degree-two criterion]\label{thm:general-degree-two}
Let $H$ be a finite hypergraph. Suppose that every vertex of $H$ lies in at most two hyperedges. Then $I_s(H;x)$ is real-rooted.
\end{proposition}

\begin{proof}
We prove that the clique graph $K(H)$ is claw-free.

Suppose, for contradiction, that $K(H)$ contains an induced claw. Let $v$ be the center of this claw, and let $u_1,u_2,u_3$ be the three leaves. Thus, $v$ is adjacent to each of $u_1,u_2,u_3$ in $K(H)$, while the leaves are not pairwise adjacent.

Since $v$ is adjacent to $u_i$ in $K(H)$, there is a hyperedge $e_i$ of $H$ containing both $v$ and $u_i$. We claim that $e_1,e_2,e_3$ are distinct. Indeed, if $e_i=e_j$ for some $i\neq j$, then that hyperedge would contain both $u_i$ and $u_j$, so $u_i$ and $u_j$ would be adjacent in $K(H)$. This contradicts the fact that the leaves of the claw are pairwise nonadjacent.

Therefore $v$ lies in the three distinct hyperedges $e_1,e_2,e_3$, so $d_H(v)\geq 3$. This contradicts the assumption that every vertex lies in at most two hyperedges. Hence $K(H)$ is claw-free.

By the Chudnovsky-Seymour theorem, $I(K(H);x)$ is real-rooted. Since strong independent sets of $H$ are exactly ordinary independent sets of $K(H)$, we have
\[
I_s(H;x)=I(K(H);x).
\]
Therefore $I_s(H;x)$ is real-rooted.
\end{proof}

The previous proposition shows that the degree-two condition is sufficient for real-rootedness in every finite hypergraph. For linear hypertrees, this condition also exactly characterizes when the clique graph is claw-free.

\begin{theorem}[Claw-free criterion for linear hypertrees]\label{thm:claw-free-criterion}
Let $H$ be a linear hypertree in which every hyperedge has size at least $2$. Then the clique graph $K(H)$ is claw-free if and only if every vertex of $H$ lies in at most two hyperedges. Equivalently,
\[
    K(H)\text{ is claw-free if and only if }
d_H(v)\leq 2\text{ for every }v\in V(H).
\]
\end{theorem}

\begin{proof}
We prove both directions.

First assume that every vertex of $H$ lies in at most two hyperedges. The proof of Proposition~\ref{thm:general-degree-two} shows that $K(H)$ is claw-free.

Conversely, assume that some vertex $v$ of $H$ lies in at least three hyperedges. We show that $K(H)$ contains an induced claw.

Choose three distinct hyperedges containing $v$, say $e_1, e_2, e_3$. Since every hyperedge has size at least $2$, we may choose vertices
\[
    u_i\in e_i\setminus\{v\}
    \quad\text{for } i=1,2,3.
\]
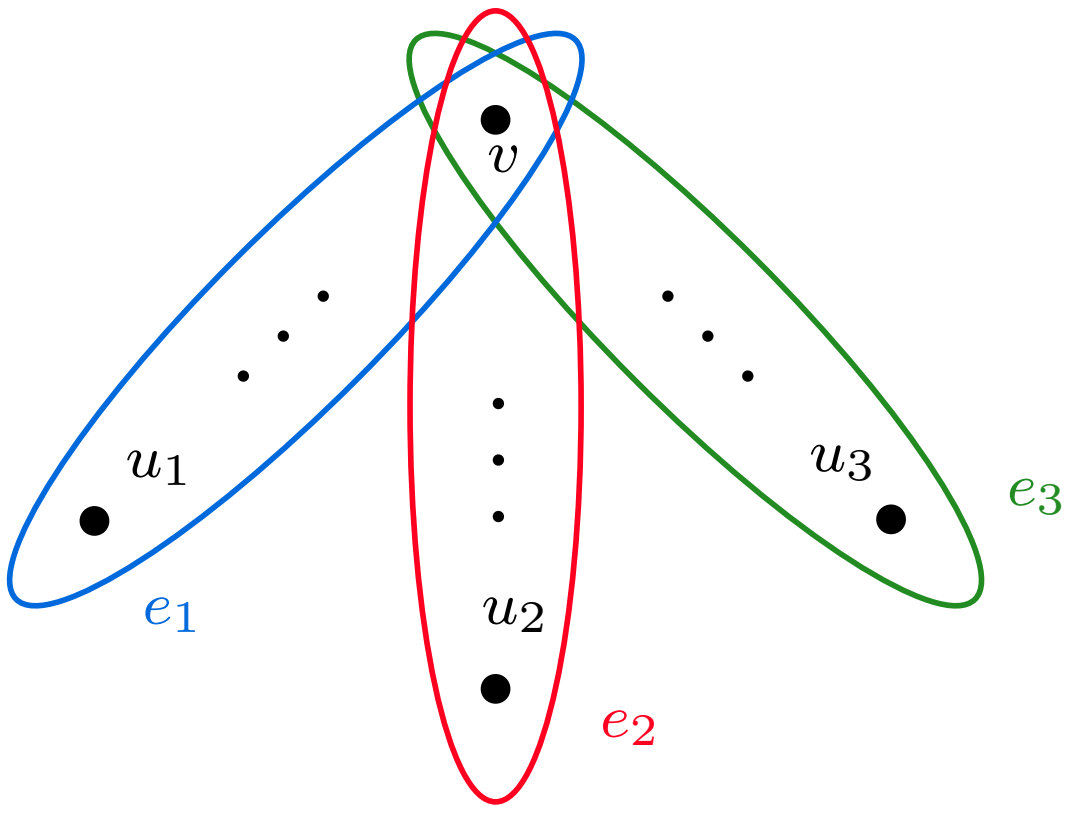
\begin{figure}[htbp]
\centering

\resizebox{0.45\textwidth}{!}{%
\tikzset{every picture/.style={line width=0.75pt}}

\begin{tikzpicture}[x=0.75pt,y=0.75pt,yscale=-1,xscale=1]

\draw  [fill={rgb, 255:red, 0; green, 0; blue, 0 }  ,fill opacity=1 ] (257.5,138.77) .. controls (258.33,137.94) and (259.68,137.94) .. (260.52,138.77) .. controls (261.35,139.61) and (261.35,140.96) .. (260.52,141.79) .. controls (259.68,142.62) and (258.33,142.62) .. (257.5,141.79) .. controls (256.66,140.96) and (256.66,139.61) .. (257.5,138.77) -- cycle ;

\draw  [color={rgb,255:red,34;green,139;blue,34},draw opacity=1 ] (315.86,55.15) .. controls (321.77,49.23) and (348.73,66.6) .. (376.06,93.94) .. controls (403.4,121.27) and (420.77,148.23) .. (414.85,154.14) .. controls (408.94,160.06) and (381.98,142.69) .. (354.65,115.35) .. controls (327.31,88.02) and (309.94,61.06) .. (315.86,55.15) -- cycle ;

\draw  [color={rgb, 255:red, 0; green, 105; blue, 219 }  ,draw opacity=1 ] (245.15,154.14) .. controls (239.23,148.23) and (256.6,121.27) .. (283.94,93.94) .. controls (311.27,66.6) and (338.23,49.23) .. (344.14,55.15) .. controls (350.06,61.06) and (332.69,88.02) .. (305.35,115.35) .. controls (278.02,142.69) and (251.06,160.06) .. (245.15,154.14) -- cycle ;

\draw  [fill={rgb, 255:red, 0; green, 0; blue, 0 }  ,fill opacity=1 ] (328.49,67.78) .. controls (329.32,66.95) and (330.68,66.95) .. (331.51,67.78) .. controls (332.34,68.61) and (332.34,69.96) .. (331.51,70.8) .. controls (330.68,71.63) and (329.32,71.63) .. (328.49,70.8) .. controls (327.66,69.96) and (327.66,68.61) .. (328.49,67.78) -- cycle ;

\draw  [fill={rgb, 255:red, 0; green, 0; blue, 0 }  ,fill opacity=1 ] (360.15,100.15) .. controls (360.34,99.95) and (360.66,99.95) .. (360.85,100.15) .. controls (361.05,100.34) and (361.05,100.66) .. (360.85,100.85) .. controls (360.66,101.05) and (360.34,101.05) .. (360.15,100.85) .. controls (359.95,100.66) and (359.95,100.34) .. (360.15,100.15) -- cycle ;

\draw  [fill={rgb, 255:red, 0; green, 0; blue, 0 }  ,fill opacity=1 ] (367.22,107.22) .. controls (367.41,107.02) and (367.73,107.02) .. (367.92,107.22) .. controls (368.12,107.41) and (368.12,107.73) .. (367.92,107.92) .. controls (367.73,108.12) and (367.41,108.12) .. (367.22,107.92) .. controls (367.02,107.73) and (367.02,107.41) .. (367.22,107.22) -- cycle ;

\draw  [fill={rgb, 255:red, 0; green, 0; blue, 0 }  ,fill opacity=1 ] (374.29,114.29) .. controls (374.48,114.09) and (374.8,114.09) .. (375,114.29) .. controls (375.19,114.48) and (375.19,114.8) .. (375,115) .. controls (374.8,115.19) and (374.48,115.19) .. (374.29,115) .. controls (374.09,114.8) and (374.09,114.48) .. (374.29,114.29) -- cycle ;

\draw  [fill={rgb, 255:red, 0; green, 0; blue, 0 }  ,fill opacity=1 ] (398.49,138.49) .. controls (399.32,137.66) and (400.68,137.66) .. (401.51,138.49) .. controls (402.34,139.32) and (402.34,140.68) .. (401.51,141.51) .. controls (400.68,142.34) and (399.32,142.34) .. (398.49,141.51) .. controls (397.66,140.68) and (397.66,139.32) .. (398.49,138.49) -- cycle ;

\draw  [color={rgb, 255:red, 255; green, 0; blue, 33 }  ,draw opacity=1 ] (330,50) .. controls (338.36,50) and (345.14,81.34) .. (345.14,120) .. controls (345.14,158.66) and (338.36,190) .. (330,190) .. controls (321.64,190) and (314.86,158.66) .. (314.86,120) .. controls (314.86,81.34) and (321.64,50) .. (330,50) -- cycle ;

\draw  [fill={rgb, 255:red, 0; green, 0; blue, 0 }  ,fill opacity=1 ] (328.49,168.49) .. controls (329.32,167.66) and (330.68,167.66) .. (331.51,168.49) .. controls (332.34,169.32) and (332.34,170.68) .. (331.51,171.51) .. controls (330.68,172.34) and (329.32,172.34) .. (328.49,171.51) .. controls (327.66,170.68) and (327.66,169.32) .. (328.49,168.49) -- cycle ;

\draw  [fill={rgb, 255:red, 0; green, 0; blue, 0 }  ,fill opacity=1 ] (299.85,100.15) .. controls (300.05,100.34) and (300.05,100.66) .. (299.85,100.85) .. controls (299.66,101.05) and (299.34,101.05) .. (299.15,100.85) .. controls (298.95,100.66) and (298.95,100.34) .. (299.15,100.15) .. controls (299.34,99.95) and (299.66,99.95) .. (299.85,100.15) -- cycle ;

\draw  [fill={rgb, 255:red, 0; green, 0; blue, 0 }  ,fill opacity=1 ] (292.78,107.22) .. controls (292.98,107.41) and (292.98,107.73) .. (292.78,107.92) .. controls (292.59,108.12) and (292.27,108.12) .. (292.08,107.92) .. controls (291.88,107.73) and (291.88,107.41) .. (292.08,107.22) .. controls (292.27,107.02) and (292.59,107.02) .. (292.78,107.22) -- cycle ;

\draw  [fill={rgb, 255:red, 0; green, 0; blue, 0 }  ,fill opacity=1 ] (285.71,114.29) .. controls (285.91,114.48) and (285.91,114.8) .. (285.71,115) .. controls (285.52,115.19) and (285.2,115.19) .. (285,115) .. controls (284.81,114.8) and (284.81,114.48) .. (285,114.29) .. controls (285.2,114.09) and (285.52,114.09) .. (285.71,114.29) -- cycle ;

\draw  [fill={rgb, 255:red, 0; green, 0; blue, 0 }  ,fill opacity=1 ] (330.5,119) .. controls (330.78,119) and (331,119.22) .. (331,119.5) .. controls (331,119.78) and (330.78,120) .. (330.5,120) .. controls (330.22,120) and (330,119.78) .. (330,119.5) .. controls (330,119.22) and (330.22,119) .. (330.5,119) -- cycle ;

\draw  [fill={rgb, 255:red, 0; green, 0; blue, 0 }  ,fill opacity=1 ] (330.5,129) .. controls (330.78,129) and (331,129.22) .. (331,129.5) .. controls (331,129.78) and (330.78,130) .. (330.5,130) .. controls (330.22,130) and (330,129.78) .. (330,129.5) .. controls (330,129.22) and (330.22,129) .. (330.5,129) -- cycle ;

\draw  [fill={rgb, 255:red, 0; green, 0; blue, 0 }  ,fill opacity=1 ] (330.5,139) .. controls (330.78,139) and (331,139.22) .. (331,139.5) .. controls (331,139.78) and (330.78,140) .. (330.5,140) .. controls (330.22,140) and (330,139.78) .. (330,139.5) .. controls (330,139.22) and (330.22,139) .. (330.5,139) -- cycle ;

\draw (327,72.4) node [anchor=north west][inner sep=0.75pt]  [font=\scriptsize]  {$v$};

\draw (263,126.4) node [anchor=north west][inner sep=0.75pt]  [font=\scriptsize]  {$u_{1}$};

\draw (326,152.4) node [anchor=north west][inner sep=0.75pt]  [font=\scriptsize]  {$u_{2}$};

\draw (384,125.4) node [anchor=north west][inner sep=0.75pt]  [font=\scriptsize]  {$u_{3}$};

\draw (266,152.4) node [anchor=north west][inner sep=0.75pt]  [font=\scriptsize,color={rgb, 255:red, 0; green, 105; blue, 219 }  ,opacity=1 ]  {$e_{1}$};

\draw (347,172.4) node [anchor=north west][inner sep=0.75pt]  [font=\scriptsize,color={rgb, 255:red, 255; green, 0; blue, 33 }  ,opacity=1 ]  {$e_{2}$};

\draw (419,131.4) node [anchor=north west][inner sep=0.75pt]  [font=\scriptsize,color={rgb,255:red,34;green,139;blue,34},opacity=1 ]  {$e_{3}$};

\end{tikzpicture}%
}

\caption{Three hyperedges $e_1,e_2,e_3$ containing a common vertex $v$, with chosen vertices $u_i\in e_i\setminus\{v\}$.}
\label{fig:three-hyperedges-common-vertex}
\end{figure}
By linearity, the vertices $u_1,u_2,u_3$ are distinct; otherwise, two of the hyperedges $e_1,e_2,e_3$ would share both $v$ and another vertex. In the clique graph $K(H)$, the vertex $v$ is adjacent to each of $u_1,u_2,u_3$, because $v$ and $u_i$ lie together in the hyperedge $e_i$. It remains to show that $u_1,u_2,u_3$ are pairwise nonadjacent in $K(H)$.

Suppose, for contradiction, that $u_i$ and $u_j$ are adjacent for some $i\neq j$. Then there is a hyperedge $f$ of $H$ containing both $u_i$ and $u_j$.

First, $f$ cannot equal $e_i$ or $e_j$. If $f=e_i$, then $u_j$ would lie in both $e_i$ and $e_j$, while $v$ also lies in both $e_i$ and $e_j$. This would make $e_i\cap e_j$ contain at least two vertices, contradicting linearity. Similarly, $f\neq e_j$. Thus $f$ is distinct from both $e_i$ and $e_j$.

Because $H$ is a hypertree, there is an ordinary tree $T$ on the vertex set $V(H)$ such that every hyperedge of $H$ induces a connected subtree of $T$. The hyperedges $e_i$ and $e_j$ both contain $v$, and they are connected subtrees of $T$. Since $H$ is linear, the distinct hyperedges $e_i$ and $e_j$ intersect only at $v$. Hence the connected subtree induced by $e_i$ and the connected subtree induced by $e_j$ meet only at $v$. Therefore the unique path in $T$ from $u_i$ to $u_j$ passes through $v$.

Now $f$ is a hyperedge containing both $u_i$ and $u_j$. Since $f$ induces a connected subtree of $T$, it must contain the entire tree path from $u_i$ to $u_j$. In particular, it must contain $v$.

Thus $f$ contains both $u_i$ and $v$. But $e_i$ also contains both $u_i$ and $v$. Therefore the two distinct hyperedges $f$ and $e_i$ intersect in at least two vertices, namely $u_i$ and $v$. This contradicts the linearity of $H$.

Hence $u_1,u_2,u_3$ are pairwise nonadjacent in $K(H)$. Therefore the four vertices $v, u_1, u_2, u_3$ form an induced claw in $K(H)$.

This proves that if some vertex of $H$ lies in at least three hyperedges, then $K(H)$ contains an induced claw. Combining the two directions proves the theorem.
\end{proof}

Proposition~\ref{thm:general-degree-two} gives another proof of the real-rootedness of linear hyperpaths (see \cite{galvinsharpe2026}), since every vertex of a linear hyperpath lies in at most two hyperedges. More generally, it applies to any hypergraph with this same degree-two property. In particular, it applies to linear hypertrees whose hyperedge-intersection pattern branches, provided that the branching occurs through different vertices rather than through one vertex contained in three or more hyperedges.

\section{Combining the Two Methods}\label{sec:combining}  

We now combine the pendant-edge transform with the clique-graph criterion. These two methods explain real-rootedness in complementary ways. The clique-graph method proves real-rootedness through claw-free graphs, while the pendant-edge transform uses the algebraic structure of the strong independence polynomial and can preserve real-rootedness even after new claws appear in the clique graph.

\begin{corollary}\label{cor:uniform-pendant-beyond-clawfree}
Let $H$ be a linear hypertree in which every hyperedge has size at least $2$, and suppose that every vertex of $H$ lies in at most two hyperedges. Let $H^{[a,b]}$ be obtained from $H$ by attaching $b$ pendant hyperedges at every vertex of $H$, where each pendant hyperedge consists of one vertex from the original hypergraph $H$ together with $a$ newly added auxiliary vertices.

If $b=1$ or $b=2$, then $I_s(H^{[a,b]};x)$ is real-rooted. Moreover, if $H$ has a vertex lying in exactly two hyperedges, then for every $b\geq 1$, the clique graph $K(H^{[a,b]})$ contains an induced claw.
\end{corollary}

\begin{proof}
Since every vertex of $H$ lies in at most two hyperedges, Proposition~\ref{thm:general-degree-two} implies that $I_s(H;x)$ is real-rooted.

Now apply Theorem~\ref{thm:real-rooted-preservation}. Since $I_s(H;x)$ is real-rooted, attaching one or two pendant hyperedges at every vertex preserves real-rootedness. Therefore $I_s(H^{[a,1]};x)$ and $I_s(H^{[a,2]};x)$ are real-rooted.

It remains to prove the final statement about induced claws. Suppose that $H$ has a vertex $v$ lying in exactly two hyperedges. Call these two hyperedges $e_1$ and $e_2$. Since every hyperedge has size at least $2$, we may choose vertices
\[
    u_1\in e_1\setminus\{v\}
    \quad \text{and} \quad
    u_2\in e_2\setminus\{v\}.
\]

Note that $u_1,u_2$ are distinct by linearity. Now consider $H^{[a,b]}$ with $b\geq 1$. Since at least one pendant hyperedge is attached at $v$, choose one such pendant hyperedge and call it $f$. This pendant hyperedge contains $v$ and $a$ newly added auxiliary vertices. Choose one auxiliary vertex
\[
    u_3\in f\setminus\{v\}.
\]

In the clique graph $K(H^{[a,b]})$, the vertex $v$ is adjacent to each of $u_1,u_2,u_3$, because each pair lies together in a hyperedge. Namely, $v$ and $u_1$ lie together in $e_1$, the vertices $v$ and $u_2$ lie together in $e_2$, and the vertices $v$ and $u_3$ lie together in $f$.

The three vertices $u_1,u_2,u_3$ are pairwise nonadjacent. The vertices $u_1$ and $u_2$ are not adjacent because $e_1$ and $e_2$ intersect only at $v$, and the same argument as in the proof of Theorem~\ref{thm:claw-free-criterion} shows that no other hyperedge can contain both $u_1$ and $u_2$. The vertex $u_3$ is new and belongs only to the pendant hyperedge $f$, so it is not adjacent to $u_1$ or $u_2$. Therefore the four vertices $v, u_1, u_2, u_3$ form an induced claw in $K(H^{[a,b]})$.

Thus, for $b=1$ and $b=2$, the strong independence polynomial of $H^{[a,b]}$ is real-rooted. However, when $H$ has a vertex lying in exactly two hyperedges, the clique graph of the transformed hypergraph contains an induced claw. This shows that the real-rootedness of these transformed hypergraphs is not explained directly by the claw-free criterion.
\end{proof}

Thus the pendant-edge transform can produce real-rooted examples beyond the direct reach of the claw-free criterion. The complementary situation is selective attachment: instead of attaching pendant hyperedges uniformly to every vertex, we may attach them only at chosen vertices, provided that no vertex ends up lying in more than two hyperedges.

\begin{corollary}\label{cor:selective-pendant-attachments}
Let $H$ be a finite hypergraph such that every vertex of $H$ lies in at most two hyperedges. Choose a subset $R\subseteq V(H)$. For each $v\in R$, attach $m_v$ pendant hyperedges at $v$, where the pendant hyperedges may have arbitrary sizes at least $2$. Suppose that
\[
d_H(v)+m_v\leq 2
\]
for every $v\in R$. In particular, $m_v\in\{0,1,2\}$ for every $v\in R$; if $H$ has no isolated vertices, for example if $H$ is a connected hypertree with at least one hyperedge, then $m_v\in\{0,1\}$.

Let $H'$ be the resulting hypergraph. Then $I_s(H';x)$ is real-rooted.
\end{corollary}

\begin{proof}
Every vertex of $H'$ lies in at most two hyperedges. Indeed, if $v$ is an original vertex not in $R$, then its hyperedge-degree is unchanged, so it is still at most two. If $v\in R$, then
\[
d_{H'}(v)=d_H(v)+m_v\leq 2
\]
by assumption. Finally, every newly added auxiliary vertex lies in exactly one new pendant hyperedge.

Therefore Proposition~\ref{thm:general-degree-two} applies to $H'$, and $I_s(H';x)$ is real-rooted.
\end{proof}

If the original hypergraph $H$ is a linear hypertree, then the resulting hypergraph $H'$ is also a linear hypertree: each new pendant hyperedge intersects the old hypergraph only at its attachment vertex, and a host tree can be enlarged by attaching the new auxiliary vertices as leaves at that vertex. However, the real-rootedness conclusion above does not require this extra structure; it follows only from the final hyperedge-degree condition.

In particular, if $H=P_{n,\ell}$ is a linear hyperpath, then one may attach one pendant hyperedge of arbitrary size to any collection of private vertices, and the resulting hypergraph has real-rooted strong independence polynomial.

Indeed, a private vertex of a linear hyperpath is, by definition, a vertex that lies in exactly one hyperedge. Attaching one pendant hyperedge at such a vertex raises its hyperedge-degree from $1$ to $2$, while all other vertices still lie in at most two hyperedges. Therefore the degree condition in Corollary~\ref{cor:selective-pendant-attachments} is satisfied, and the resulting strong independence polynomial is real-rooted.

\section{Further Questions}\label{sec:further-questions}

The results above suggest several further questions.

First, it would be useful to understand whether the pendant-edge transform can be adapted to nonuniform attachment patterns. The current transform depends on the fact that every vertex of the original hypergraph receives the same number of pendant hyperedges of the same size. Partial hypercombs do not satisfy this uniformity, so a different recurrence or multivariable refinement may be needed.

Second, the general degree-two criterion identifies a broad class of hypergraphs whose strong independence polynomials are real-rooted: namely, those in which every vertex lies in at most two hyperedges. For linear hypertrees, Theorem~\ref{thm:claw-free-criterion} shows that this degree condition is exactly the condition that the clique graph is claw-free. Corollary~\ref{cor:selective-pendant-attachments} shows that this method can handle selective pendant attachments, but only when the final hyperedge-degree of every vertex remains at most two. This leaves open the question of what can be said when some vertices lie in three hyperedges. Such vertices create induced claws in the clique graph, so the Chudnovsky-Seymour theorem no longer applies directly.

Third, the sharpness result for the pendant-edge transform, Theorem~\ref{thm:sharpness}, shows that real-rootedness preservation cannot be extended to uniform pendant attachments with $b\geq 3$ in any positive-degree real-rooted case. However, weaker properties such as log-concavity or unimodality may still survive in special cases.

These questions connect directly to the questions posed by Galvin and Sharpe \cite{galvinsharpe2026} at the end of their introduction. In particular, they ask:
\begin{enumerate}
    \item whether the strong independent set sequence of every linear hypertree is unimodal;
    \item if not, whether the same question has an affirmative answer for linear uniform hypertrees;
    \item what changes if strong independent sets are replaced by weak independent sets; and
    \item whether the gap of length $O(\sqrt n)$ in their almost-unimodality result for uniform linear hypercombs can be shortened or eliminated.
\end{enumerate}
Together, these questions show that partial hypercombs and related hypercaterpillar-like hypertrees remain a natural next target for extending real-rootedness methods beyond the uniform-attachment and degree-two settings.

\section*{Acknowledgements}

The author gratefully acknowledges the support of the Center for Mathematical Sciences and Applications, the Harvard College Research Program, and the Harvard Department of Mathematics. The author thanks Philip Matchett Wood for generous guidance, encouragement, and feedback throughout this paper and also thanks John Wesley Cain for helpful comments.


\begin{thebibliography}{99}

\bibitem{alavi1987}
Y. Alavi, P. J. Malde, A. J. Schwenk, and P. Erd\H{o}s,
\textit{The vertex independence sequence of a graph is not constrained},
Congressus Numerantium \textbf{58} (1987), 15--23.

\bibitem{chudnovskyseymour2007}
M. Chudnovsky and P. Seymour,
\textit{The roots of the independence polynomial of a clawfree graph},
Journal of Combinatorial Theory, Series B \textbf{97} (2007), 350--357.

\bibitem{decaria2025}
P. De Caria Di Fonzo,
\textit{Hypertrees and their host trees: a survey},
arXiv:2504.15570v2 (2025).

\bibitem{flament1978}
C. Flament,
\textit{Hypergraphes arbores},
Discrete Mathematics \textbf{21} (1978), 223--227.

\bibitem{galvin2025}
D. Galvin,
\textit{Trees with non log-concave independent set sequences},
arXiv:2502.10654 (2025).

\bibitem{galvinhilyard2018}
D. Galvin and J. Hilyard,
\textit{The independent set sequence of some families of trees},
Australasian Journal of Combinatorics \textbf{70} (2018), 236--252.

\bibitem{galvinsharpe2026}
D. Galvin and C. Sharpe,
\textit{Independent set sequence of some linear hypertrees},
Australasian Journal of Combinatorics \textbf{94}(1) (2026), 93--121.

\bibitem{kadrawilevit2025}
O. Kadrawi and V. E. Levit,
\textit{The independence polynomial of trees is not always log-concave starting from order 26},
Ars Mathematica Contemporanea \textbf{25} (2025), Paper No. 3.

\bibitem{slater1978}
P. J. Slater,
\textit{A characterization of soft hypergraphs},
Canadian Mathematical Bulletin \textbf{21} (1978), 335--337.

\bibitem{stanley1989}
R. P. Stanley,
\textit{Log-concave and unimodal sequences in algebra, combinatorics and geometry},
Annals of the New York Academy of Sciences \textbf{576} (1989), 500--535.

\bibitem{wangzhu2011}
Y. Wang and B.-X. Zhu,
\textit{On the unimodality of independence polynomials of some graphs},
European Journal of Combinatorics \textbf{32} (2011), 10--20.

\bibitem{zhuchen2019}
B.-X. Zhu and Y. Chen,
\textit{Log-concavity of independence polynomials of some kinds of trees},
Applied Mathematics and Computation \textbf{342} (2019), 35--44.

\bibitem{zhuzhu2024}
A. M. Zhu and B.-X. Zhu,
\textit{Trees with real rooted independence polynomials},
Frontiers of Mathematics \textbf{19} (2024), 495--508.

\bibitem{rosenfeld2010}
V. R. Rosenfeld,
\textit{The independence polynomial of rooted products of graphs},
Discrete Applied Mathematics \textbf{158} (2010), 551--558.

\bibitem{levitmandrescu2016}
V. E. Levit and E. Mandrescu,
\textit{On the independence polynomial of the corona of graphs},
Discrete Applied Mathematics \textbf{203} (2016), 85--93.

\bibitem{agnarssonhalldorsson2005}
G. Agnarsson and M. M. Halldórsson,
\textit{Strong colorings of hypergraphs},
in \textit{Approximation and Online Algorithms}, WAOA 2004,
Lecture Notes in Computer Science \textbf{3351},
Springer, Berlin, 2005, 253--266.

\end{thebibliography}
\end{document}